\documentclass{amsart}
\usepackage{natbib}

\usepackage{graphicx}%
\usepackage{multirow}%
\usepackage{amsmath,amssymb,amsfonts}%
\usepackage{amsthm}%
\usepackage{mathrsfs}%
\usepackage[title]{appendix}%
\usepackage{xcolor}%
\usepackage{textcomp}%
\usepackage{manyfoot}%
\usepackage{booktabs}%
\usepackage{algorithm}%
\usepackage{algorithmicx}%
\usepackage{algpseudocode}%
\usepackage{listings}%

\newtheorem{theorem}{Theorem}[section]

\newtheorem{example}[theorem]{Example}%
\newtheorem{remark}[theorem]{Remark}%
\newtheorem{corollary}[theorem]{Corollary}%

\newtheorem{definition}[theorem]{Definition}%
\newtheorem{lemma}[theorem]{Lemma}

\begin{document}
\title[ssdf-absorbing ideals of a commutative ring]{semi-square-difference
	factor absorbing ideal
	\\ of a commutative ring}

	\author{ Ayman Badawi}
\address{department of Mathematics  $\&$ Statistics, The American University of Sharjah, P.O.  Box 26666, Sharjah, United Arab Emirates.}
\email{abadawi@aus.edu}

\author{Sabrina Najafi}
\address {Faculty of Mathematics, Khajeh Nasir Toosi University of Technology, P.O. Box 19395-5746, Tehran, 10587, Iran}
\email{sabri.najafi@email.kntu.ac.ir}

\date{\today}
\begin{abstract}
	 The main purpose of this article is to introduce the new notion of a \emph{semi-square-difference factor absorbing (ssdf-absorbing)} ideal of a commutative ring $R$ with $1\not = 0$, which generalizes the concept of prime ideals in commutative rings. An ideal $I$ of $R$ is called an ssdf-absorbing ideal if whenever $a^2 - a \in I$ for some $a \in R$, then $a \in I$ or $a-1 \in I$. In this paper, we study several properties of ssdf-absorbing ideals and characterize them in quasi-local rings, von Neumann regular rings, principal ideal domains, and other classes of rings.
 \end{abstract}

\maketitle

\section{Introduction}\label{sec1}
Throughout this paper, $R$ is a commutative ring with identity $ 1\neq 0$.
In ring theory, studying new classes of ideals provides an effective approach to understanding the structural properties of rings. In this paper, we introduce a novel type of ideal, called a { \it semi-square-difference factor absorbing (ssdf-absorbing )} ideal of  $R$.  More precisely, if $R$ is a ring and $I$ is a proper ideal of $R$, then we say $I$ is an {\it ssdf-absorbing} ideal of $R$ if whenever $a \in R$ such that $a^2 - a \in I$, then $a \in I$ or $a - 1 \in I$. This notion generalizes prime ideals and $2$-absorbing ideals, which play a fundamental role in commutative algebra (see \cite{ANDERSON, BADAWI, sdf-ideal}). Every prime ideal is an ssdf-absorbing ideal; however, the converse need not hold. The concept of {\it square-difference factor absorbing ideal (sdf-absorbing ideal)} was introduced in 2025. We recall from \cite{sdf-ideal} that a proper ideal $I$ of $R$ is called a square-difference factor absorbing ideal (sdf-absorbing ideal) if whenever $a^2 - b^2 \in I$ for some nonzero $a, b \in R$, then $a-b \in I$ or $a+b \in I$. We compare these two notions through an example (Example \ref{ssdf-sdf}), and we will show that the two concepts are logically independent. S. Hizem continued the study of sdf-absorbing ideals in commutative rings \cite{sh}. The authors in \cite{sdfp-ideal} extended the concept of sdf-absorbing ideals to sdf-absorbing primary ideals in commutative rings.

In the second Section, we investigate some properties of ssdf-absorbing ideals, particularly in von Neumann regular rings, as well as in quasi-local rings and principal ideal domains (PIDs). We show (Theorem \ref{trivial}) that a proper ideal $I$ of $R$ is an ssdf-absorbing ideal of $R$ if and only if $R/I$ has only the  idemponents $0+I$ and $1 + I$. We show (Corollary \ref{nc1}) that every proper ideal of $R$ is an ssdf-absorbing ideal of $R$ if and only if $R$ is a quasi-local ring. We show (Theorem \ref{radical}) that an ideal $I$ of a ring $R$ is an ssdf-absorbing ideal of $R$ if and only if $\sqrt{I}$ is an ssdf-absorbing ideal. We give a sufficient condition (Theorem \ref{ssdf-prime}) for an ssdf-absorbing ideal of a ring $R$ to be a prime ideal of $R$. If $R$ be a von Neumann regular ring, we show (Theorem \ref{ssdf-prime-vnr}) that every ssdf-absorbing ideal of $R$ is a prime ideal of $R$. Consequently, we show (Theorem \ref{ssdf-vnr} ) that every nonzero proper ideal of a non-quasi-local ring $R$ is an ssdf-absorbing ideal of $R$ if and only if $R$ is a von Neumann regular ring with exactly two maximal ideals.  We also characterize ssdf-absorbing ideals in PIDs: an ideal is an ssdf-absorbing ideal if and only if it is a primary ideal (Theorem \ref{ssdf-pid}).

In the third Section, we investigate the stability of ssdf-absorbing ideals under ring homomorphisms,  direct products of rings,  Polynomial rings, and localization of rings. For example, we show (Theorem \ref{ssdf-homo}) that if $\varphi: R \to  S$ is a surjective ring homomorphism such that $\varphi(1) = 1$, then there exists a one-to-one correspondence between the ssdf-absorbing ideals of $R$ containing $\ker (\varphi) $ and the ssdf-absorbing ideals of $S$. If $R = R_1 \times R_2$ for some rings $R_1, R_2$ and $F$ is a proper ideal of $R$, we show (Theorem \ref{product}) that $F$ is ssdf-absorbing ideal of $R$ if and only if $F = I_1 \times R_2$ for some ssdf-absorbing ideal $I_1$ of $R_1$ or $F = R_1 \times I_2$ for some ssdf-absorbing ideal $I_2$ of $R$.

Finally, in the last Section, we study ssdf-absorbing ideals in idealization rings and amalgamation rings. We show (Theorem \ref{t-r(+)m}) that If $A = R(+) M$ for some ring $R$ and some $R$-module $M$, then a proper ideal $F = I (+) N$ of $A$ for some proper ideal $I$ of $R$ and some submodule $N$ of $M$ such that $IM \subseteq N$ is an ssdf-absorbing ideal of $A$ if and only if $I$ is an ssdf-absorbing ideal of $R$. Let $R, S$ be commutative rings, $f:R\to S$ be a ring homomorphism such that $f(1) = 1$, $J$ be an ideal of $S$,
and let $I$ be a proper ideal of $R$. Then we show (Theorem \ref{AMAL}) that $I\bowtie_J S$  is an ssdf-absorbing ideal of $ R\bowtie_J S$ if and only if $I$ is an ssdf-absorbing ideal of $R$.

Recall that a ring $R$ with exactly one maximal ideal is called a {\it quasi-local} ring (\cite{SHARP}).  The elements $0, 1 \in R$ are called the {\it trivial} idempotents of $R$.
Moreover, a {\it von Neumann regular} ring is a ring in which, for every element $a$, there exists an element $b$ such that $a = aba$ (for example, see \cite{Goodearl,kaplansky, FILD, huckaba, na, naa}). Also,
in a PID, every ideal is generated by a single element. Let $R$ be a ring. If $I$ is a proper ideal of $R$, then $\sqrt{I}$ denotes the radical of $I$,  $R[x]$  denotes the polynomial ring over $R$, $nil(R)$ denotes the ideal of nilpotent elements of $R$, and $J(R)=\bigcap_{M_i \in \mathrm{Max}(R)} M_i$. As usual, $Z$ denotes the ring of all integers and $\mathbb{Z}_n$ denotes the ring of integers modulo $n$.

\vspace{0.5cm}
{\section{Properties of ssdf-Absorbing Ideals
}}\label{two2}

\begin{definition}
	Let $I$ be a proper ideal of a ring $R$.
We say that	$I$ is a
\emph{semi-square-difference
	factor absorbing ideal (ssdf-absorbing ideal)} if whenever
	$a^{2} - a \in I$ for some $a \in R$, then $a \in I$ or $a-1 \in I$.
\end{definition}
We have the following result.
\begin{theorem} \label{local}
	Let $R$ be a quasi-local ring with maximal ideal $M$. Then every proper ideal $I$ of $R$ is an ssdf-absorbing ideal.
\end{theorem}

\begin{proof}
	Let $ I$ be a proper ideal of $R$.
	Assume that $a^2-a\in I$ for some  $a\in R$.
	If  $a$ is a unit of $R$, then it is clear that $a-1 \in I$. Hence,
	assume that $a$ is not a unit of $R$. Since $J(R) = M$ and $I \subseteq M$, $a-1$ is a unit of $R$. Since $a(a-1) \in I$ and $a-1$ is a unit of $R$, we conclude that $a \in I$. Thus $I$ is an ssdf-absorbing ideal of $R$.
\end{proof}
\begin{example}\label{e-local}
	\begin{enumerate}
		\item Let $A = Z[i]$ and $P = 11A$. Since $R = A_P$ is a quasi-local ring, every proper ideal of $R$ is an ssdf-absorbing ideal of $R$ by Theorem \ref{local}.
		\item Let $A = Z[X_1, X_2, X_3]$ and $P = (X_1, X_2, X_3)Z[X_1, X_2, X_3]$. Since $R = A_P$ is a quasi-local ring, every proper ideal of $R$ is an ssdf-absorbing ideal of $R$ by Theorem \ref{local}.
		\item Let $R = Z_{125}$. Since $R$ is a quasi-local ring, every proper ideal of $R$ is an ssdf-absorbing ideal of $R$ by Theorem \ref{local}.
	\end{enumerate}
	\end{example}
The hypothesis that $R$ is a quasi-local ring is crucial in Theorem \ref{local}. We have the following example. The converse of Theorem \ref{local} is true by Theorem \ref{local2}.
\begin{example}\label{eb1}
	\begin{enumerate}
		
\item	Let $R = \mathbb{Z}_{12}$ and $I = 6R = \{0, 6\}$. Then $3(3-1) = 6 \in I$, but neither $3\in I$ nor $3-1 = 2 \in I$.
\item Let $R = Z$, and I = 15Z. Let $x = 10 \in R$. Then $x(x-1)_= 90 \in I$, but neither $x = 10 \in I$ nor $x-1 = 9 \in I$.
\end{enumerate}
\end{example}

	\begin{theorem} \label{power}
		Let $I$ be an ssdf-absorbing ideal of $R$. Then $I^m$ is an ssdf-absorbing ideal of $R$ for every integer $m \geq 1$.
		 In particular, if $P$ is a prime ideal of $R$, then $P^m$ is an ssdf-absorbing ideal of $R$ for every integer $m \geq 1$.
	\end{theorem}
	\begin{proof}
		We prove it by induction on $m$. If $m = 1$, then $I$ is an ssdf-absorbing ideal of $R$ by hypothesis. Assume that $I^k$ is an ssdf-absorbing ideal of $R$ for some integer $k \geq 1$. We show that $I^{k+1}$ is an ssdf-absorbing ideal of $R$. Assume that $a(a-1) \in I^{k+1}$ for some $a \in R$. Since $I^{k+1} \subseteq I^k$, we conclude that $a(a-1) \in I^k$. Hence $a \in I^k$ or $a-1 \in I^{k}$. Without loss of generality, we may assume that $a \in I^k$. Since $1 = a + 1 - a$, we have $a = a^2 + a(1-a)$. Since $a \in I^k \subseteq I$, $a^2 \in I^{k+1}$. Since $a(1-a)= -a(a -1) \in I^{k+1}$ by hypothesis and $a^2 \in I^{k+1}$, we conclude that $a = a^2 + a(1-a) \in I^{k+1}$.
	\end{proof}

	\par The following theorem provides an equivalent characterization of ssdf-absorbing ideals.
	
	\begin{theorem}\label{trivial}
		Let $I$ be a proper ideal of a ring $R$. Then $I$ is an ssdf-absorbing ideal of $R$ if and only if the quotient ring $R/I$ has only the trivial idempotents.
	\end{theorem}
		\begin{proof}
		Suppose that $I$ is an ssdf-absorbing ideal of $R$.  Let $x+I \in R/I$ be an idempotent element of $R/I$ for some $x \in R$. Then $(x+I)^2 = x^2 + I = x+I$. Hence  $ x^2 - x \in I.$ Since $I$ is an ssdf-absorbing ideal of $R$, we have $x \in I$ or $x-1 \in I$.  Thus $x+I = 0 + I$ or $x+I = 1 + I$.  Hence $R/I$ has only the trivial idempotents. Conversely, suppose that $R/I$ has only the idempotents. Assume that $x^2 - x \in I$ for some $x \in R$. Then in $R/I$, we have $(x+I)^2 = x+I.$ Hence $x+I$ is an idempotent. Since $R/I$ has only the trivial idempotents, we have $x+I = 0 + I$ or $x+I = 1 + I$. Hence  $x \in I$ or $x-1 \in I$.  Thus $I$ is an ssdf-absorbing ideal of $R$.
	\end{proof}
	
	\begin{theorem}\label{comaximal}
		Let $I_1, I_2$ be comaximal proper ideals of $R$. Then $K= I_1I_2$ is never an ssdf-absorbing ideal of $R$.
	\end{theorem}
	\begin{proof}
		Since $I_1, I_2$ are comaximal, we conclude that $R/K \cong A = R/I_1 \times R/I_2$ by the Chinese remainder Theorem. It is clear that $A$ has nontrivial idempotent elements. Thus $R/K$ has nontrivial idempotents. Hence $K$ is not an ssdf-absorbing ideal of $R$ by Theorem \ref{trivial}.
		\end{proof}
		The hypothesis "comaximal" in Theorem \ref{comaximal} is crucial, see Example \ref{ne2}. In the following result, we prove the converse of Theorem \ref{local}.
	
	\begin{theorem}\label{local2}
		Assume that every proper ideal of $R$ is an ssdf-absorbing ideal. Then $R$ is quasi-local.
	\end{theorem}
	\begin{proof}
		Assume that $M_1, M_2$ are two distinct maximal ideals of $R$. Then $M_1M_2$ is never an ssdf-absorbing ideal of $R$ by Theorem \ref{comaximal}. Thus $R$ must have exactly one maximal ideal. Hence $R$ is quasi-local.
			\end{proof}
			Combining Theorem \ref{local} and Theorem \ref{local2}, we have the following corollary.
			\begin{corollary}\label{nc1}
				Every proper ideal of a ring $R$ is an ssdf-absorbing ideal if and only if $R$ is quasi-local.
				\end{corollary}
	We recall the following result.
	\begin{lemma} (\cite[Proposition 7.14]{Nath} \label{idempotent}
		If $S$ is a ring and $K$ is a nil ideal of $S$, then the natural map $S \to S/K$ induces a bijection between the idempotents of $S$ and the idempotents of $S/K$.
				\end{lemma}

	\begin{theorem} \label{radical}
		Let $R$ be a ring and $I$ be a proper ideal of $R$. Then $I$ is an ssdf-absorbing ideal of $R$ if and only if $\sqrt{I}$ is an ssdf-absorbing ideal of $R$.
	\end{theorem}
	
	\begin{proof}
		Assume that $I$ is an ssdf-absorbing ideal of $R$. Let $S = R/I$ and let $K = Nil(S) = \sqrt{I}/I$. Note that $K$ is the nilradical ideal of $S$. Since $I$ is an ssdf-absorbing ideal, $S$ has only the trivial idempotents by Theorem \ref{trivial}. Thus  $S/K$  also has only the trivial idempotents by Lemma \ref{idempotent}. Since  $S/K \cong R/\sqrt{I}$, we conclude that $R/\sqrt{I}$ has only the trivial idempotents. Thus $\sqrt{I}$ is an ssdf-absorbing ideal of $R$ by Theorem \ref{trivial}.
		
		Conversely, assume that $\sqrt{I}$ is an ssdf-absorbing ideal. Then $R/\sqrt{I}$ has only the trivial idempotents by Theorem \ref{trivial}. Let $S = R/I$ and $K = \sqrt{I}/I$. Since $S/K \cong R/\sqrt{I}$ and $R/\sqrt{I}$ has only the trivial idempotents, we conclude that $S = R/I$ has only the trivial idempotents by Lemma \ref{idempotent}. Thus  $I$ is an ssdf-absorbing ideal of $R$ by Theorem \ref{trivial}.
		
	\end{proof}
	In light of Theorem \ref{radical}, we have the following corollary.
	\begin{corollary}\label{nc2}
		Let $I$ be a proper ideal of $R$. If $\sqrt{I}$ is a prime ideal of $R$, then $I$ is an ssdf-absorbing ideal of $R$. In particular, if $I$ is a primary ideal of $R$, then $I$ is an ssdf-absorbing ideal of $R$.
		\end{corollary}
	The following is an example of an ssdf-absorbing ideal $I$ of a ring $R$ where $\sqrt{I}$ is not a prime ideal of $R$.
	\begin{example}\label{ne2}
		Let $R = Z[x, y]$, and $I = x^2y^2R$. Then $\sqrt{I} = xyR$ is not a prime ideal of $R$. Assume that $f(x, y) \not = 1$ and $f(x, y)(f(x, y) - 1) \in xyR$. Then it is easy to conclude that $f(x, y) \in xyR$ or $f(x, y) - 1 \in xyR$. Thus $\sqrt{I}$ is an ssdf-absorbing ideal of $R$. Hence $I$ is an ssdf-absorbing ideal of $R$ by Theorem \ref{radical}. Note that $\sqrt{I} = xyR$ is a product of two prime ideals of $R$, and hence the hypothesis "comaximal"  in Theorem \ref{comaximal} is crucial.
	\end{example}

	In the following result, we give a sufficient condition for an ssdf-absorbing ideal to be a prime ideal.
	
	\begin{theorem}\label{ssdf-prime}
		Let $R$ be a ring and $I$ be an ssdf-absorbing ideal of $R$. The following statements are equivalent.
		\begin{enumerate}
			\item $I$ is a prime ideal of $R$.
			\item If whenever $xy \in I$ for some $x, y \in R$, then $x^2 - x \in I$ or $y^2 - y \in I$.
		\end{enumerate}
		
	\end{theorem}
	
	\begin{proof}
		$(1) \rightarrow (2)$. Assume that $I$ is a prime ideal of $R$. Let $xy \in I$ for some $x, y \in R$. Then $x \in I$ or $y \in I$. Hence $x^2 - x \in I$ or $y^2 - y \in I$.
		
		$(2) \rightarrow (1)$. Assume that $xy \in I$ for some $x, y \in R$. Without lost of generality, we may assume that $x^2 - x \in I$. Since $I$ is an ssdf-absorbing ideal of $R$, we have $x \in I$ or $x - 1 \in I$. If $x \in I$, then we are done. Hence assume that $x \not \in I$. Thus $1 - x = - (x-1) \in I$. Since $yx \in I$ and $y(1-x) \in I$, we conclude that $y = yx + y(1 - x) \in I$.  Thus $I$ is a prime ideal of $R$.
		
	\end{proof}
		
	\par Next, we study the relationship between an ssdf-absorbing ideal and its image in the reduced ring $R/N$, where $N$  is the nilradical of $R$.
	\begin{theorem}
		Let $R$ be a commutative ring, $N$ be  the nilradical of $R$ and $I$ be a proper ideal of $R$. Then $I$  is an ssdf-absorbing ideal of $R$ if and only if $I + N$ is an ssdf-absorbing ideal of $R$ if and only if $(I+N)/N$ is an ssdf-absorbing ideal of $R/N$.
	\end{theorem}
	\begin{proof}
	 The natural surjective ring homomorphism from $ R/I \to R/(I+N)$
		has kernel $(I+N)/I \subseteq R/I$, which is a nil ideal of $R/I$ (since $N$ is the nilradical ideal of $R$).
		Hence,  $(R/I)/((I+N)/I)\cong R/(I+N)$.	Thus by Theorem \ref{trivial} and Lemma \ref{idempotent}, $I$  is an ssdf-absorbing ideal of $R$ if and only if $I+N$ is an ssdf-absorbing ideal of $R $ if and only if  $(I+N)/N$  is an ssdf-absorbing ideal of $R/N$, where the last equivalence holds because $R/(I+N) \cong (R/N)/((I+N)/N)$.
	\end{proof}
	\par
We recall from \cite{Goodearl} that a ring $R$ (associative, not necessarily commutative) is called a von Neumann regular ring if for every $a \in R$ there exists a $b \in R$ such that $a = aba$. Setting $e = ab$, we have $e^2 = e$ and $aR = eR$. Also, it is known that a commutative ring $R$ is a von
Neumann regular ring if and only if $R$ is reduced and $dim(R) = 0$ (for example, see \cite {huckaba}).

\begin{remark}\label{reu}
	It is known (for example, see \cite{na} and \cite{naa}) that if $R$ is a commutative von Neumann regular ring and $x \in R$, then $x = eu$ for some idempotent $e$ of $R$ and a unit $u$ of $R$.
\end{remark}
In the following result, we characterize ssdf-absorbing ideals in von Neumann regular rings.
\begin{theorem} \label{ssdf-prime-vnr}
	Let $R$ be a von Neumann regular ring and  $I$ be an ssdf-absorbing ideal  of $R$. Then $I$ is a prime ideal of $R$.
\end{theorem}
\begin{proof}
	Assume that $xy \in I$ for some $x, y \in R$. Since $R$ is a von Neumann regular ring, we conclude that $x = eu, y = fv$ for some idempotents $e, f \in R$ and units $u, v$ of $R$ by Remark \ref{reu}. Assume that $x \not \in I$. Then $e \not \in I$. Since  $e(e - 1) = 0 \in I$ and $e \not \in I$, we conclude that $e - 1 \in I$. Since $1 = e + 1 -e$, we have $y = ye + y(1 - e)$. Since $xy \in I$ by hypothesis, it is clear that $ye \in I$. Since $e - 1 \in I$, we conclude that $y(1-e) = -y(e - 1) \in I$. Since $ye \in I$ and $y(1 - e) \in I$, we conclude that $y = ye + y(1-e) \in I$.
	Thus $I$ is a prime ideal of $R$.
\end{proof}
We have the following example.
\begin{example}\label{v-e}
	Let $R = F_1 \times F_2 \times F_3$ for some fields $F_1, F_2, F_3$. Then $R$ is a von Neumann regular ring. Let $I_1 = \{0\} \times F_2 \times \{0\}$, $I_2 = \{0\} \times \{0\} \times F_3$, $I_3 = F_1 \times \{0\} \times \{0\}$, and $I_4 = \{(0, 0, 0)\}$. Then each $I_i$, $i \in \{1, 2, 3, 4\}$, is not a prime ideal of $R$. Thus each $I_i$, $i \in \{1, 2, 3, 4\}$, is not an ssdf-absorbing ideal of $R$ by Theorem \ref{ssdf-prime-vnr}.
	
\end{example}
\begin{theorem} \label{ssdf-vnr} Let $R$ be a ring that is not a quasi-local. The following statements are equivalent.
	\begin{enumerate}
		\item Every nonzero proper ideal of $R$ is an ssdf-absorbing ideal.
		\item $R$ has exactly two maximal ideals $M_1, M_2$ such that $M_1M_2 = \{0\}$.
		\item $R$ is a von Neumann regular ring with exactly two nonzero proper ideals $I_1, I_2$ such that each $I_i$, $i \in \{1, 2\}$, is a maximal ideal of $R$.
		\item $R \cong F_1 \times F_2$ for some fields $F_1, F_2$.
		
			\end{enumerate}
\end{theorem}
\begin{proof}
	$(1) \rightarrow (2)$. Assume that every nonzero proper ideal of $R$ is an ssdf-absorbing ideal. Since $\{0\}$ is not an ssdf-absorbing ideal of $R$, we conclude that $R$ is not a quasi-local ring by Theorem \ref{local}. Let $M_1, M_2$ be maximal ideals of $R$. Then $M_1M_2$ is not an ssdf-absorbing ideal of $R$ by Theorem \ref{comaximal}. Thus $M_1M_2 = \{0\}$. Assume that $M_3$ is a maximal ideal of $R$. Since $M_1M_2 = \{0\} \subset M_3$, we conclude that that $M_3 = M_1$ or $M_3 = M_2$. Thus $R$ has exactly two maximal ideals $M_1, M_2$ such that $M_1M_2 = \{0\}$.
	
	$(2) \rightarrow (3)$. Assume that $R$ has exactly two maximal ideals $M_1, M_2$ such that $M_1M_2 = \{0\}$. Then $R \cong A = R/M_1 \times R/M_2$ by the Chinese remainder Theorem, i.e., $R$ is ring-isomerphic to a product of two field. Thus $R$ is a von Neumann regular ring. It is clear that every nonzero ideal of $A$ is a maximal ideal. Hence $M_1, M_2$ are the only nonzero proper ideals of $R$.
	
	$(3) \rightarrow (4)$. Assume that $R$ is a von Neumann regular ring with exactly two maximal ideals $M_1, M_2$. Since $J(R) = M_1M_2 = M_1 \cap M_2 = \{0\}$, we conclude that $R\cong F_1 \times F_2$ for some fields $F_1, F_2$.
	
	$(4) \rightarrow (1)$. Assume that $R\cong F_1 \times F_2$ for some fields $F_1, F_2$. Then every nonzero proper ideal of $R$ is a maximal ideal of $R$. Thus every nonzero proper ideal of $R$ is an ssdf-absorbing ideal of $R$.
	
\end{proof}

\begin{corollary}\label{cv}
	Let $R$ be a von Neumann regular ring. Then every proper ideal of $R$ is an ssdf-absorbing ideal if only if $R$ is a field.
	
\end{corollary}
\begin{proof}
	Suppose that every proper ideal of $R$ is an ssdf-absorbing ideal of $R$. Then $R$ is a quasi-local ring by Theorem \ref{local}. Hence $0, 1$ are the only idempotents of $R$. Thus $R$ is a field by Remark \ref{reu}. Assume $R$ is a field. Since $\{0\}$ is the only proper ideal of $R$, it is clear that every proper ideal of $R$ is an ssdf-absorbing ideal of $R$.
\end{proof}

Note that if $R$ is an integral domain, then $\{0\}$ is an ssdf-absorbing ideal of $R$.  We recall that an integral domain $R$ is called a {\it principal ideal domain (PID)} if every ideal of $R$ is generated by one element of $R$.

\begin{theorem}\label{ssdf-pid}
	Let $R$ be a PID and let $I$ be a nonzero proper ideal of $R$. Then $I$ is an ssdf-absorbing ideal if and only if $I$ is  a primary ideal of $R$ if and only if $I = (p^k)$ for some prime element $p$ of $R$ and some integer $k\ge1$.
\end{theorem}
\begin{proof}
 	Let $I$ be a nonzero proper ideal of $R$. Then $I = xR = (x)$ for some nonzero $x \in R$. Since $R$ is a UFD, we have $x = p_1^{m_1} \cdots p_k^{m_k}$ for some prime elements $p_1, ..., p_k$ of $R$ and some integers $m_1, ... , m_k \geq 1$. Assume that $I$ is an ssdf-absorbing ideal of $R$. Then  $R/I \cong R/(p_1^{m_1}) \times \cdots \times R/(p_k^{m_k})$ has only the trivial idempotents by Theorem \ref{trivial}. Thus $k = 1$ and $x = p_1^{m_1}$ is a primary ideal of $R$. Conversely, assume that $I$ is a primary ideal of $R$. Then, it is known that $I = p^k$ for some prime element $p \in R$ and some integer $k \geq 1$.  Hence $I$ is an ssdf-absorbing ideal of $R$ by Theorem \ref{radical}.
 	\end{proof}

We have the following example.
\begin{example}
	\begin{enumerate}
		\item Let $R = Z$ and $I$ be a proper ideal of $R$. Then, by Theorem \ref{ssdf-pid}, $I$ is an ssdf-absorbing ideal of $R$ if and only if $I = \{0\}$ or $ I =p^kR$ for some prime $p$ of $R$ and some integer $k\ge1$.
\item Let $R = Z[i]$ and $p \in Z$ be a positive prime integer. Then, by Theorem \ref{ssdf-pid}, $I = p^k$ for some integer $k \geq 1$ is an ssdf-absorbing ideal of $R$ if and only if $p = 2$ or $p \ (mod \ 4) = 3$.  Since $13Z[i]$ and $5Z[i]$ are not primary ideals of $Z[i]$, we conclude that $13Z[i]$ and $5Z[i]$ are not ssdf-absorbing ideals of $R$. Since $2 + 3i$ is a prime element of $R$, we have $(2 + 3i)^kR$ is an ssdf-absorbing ideal of $R$ for every integer $k \geq 1$.
	\item Let $F$ be a field, $R = F[X]$ and $I$ be a proper ideal of $R$. Then, by Theorem \ref{ssdf-pid}, $I$ is an ssdf-absorbing ideal of $R$ if and only $I = \{0\}$ or $I = f(x)^kR$ for some irreducible polynomial $f(x)$ of $R$ and some integer $k \geq 1$.
	\end{enumerate}
\end{example}
Let $R$ be a ring.	In the following result, we study ssdf-absorbing ideals in the polynomial ring $R[X]$.
\begin{theorem}\label{ssdf-poly}
	Let $R$ be a ring  and $I$ be a proper ideal of $R$.
	Then:
	\begin{enumerate}
		\item
		$(I,X) = I + XR[X]$ is an ssdf-absorbng ideal of $R[X]$ if and only if $I$ is an ssdf-absorbing of $R$.
		\item
		$XR[X]$ is an ssdf-absorbing ideal of $R[X]$ if and only if $\{0\}$ is an ssdf-absorbing ideal of $R$;
		equivalently, $XR[X]$ is an ssdf-absorbing ideal of $R[X]$ if and only if $0$ and $1$ are the only idempotents of $R$.
	\end{enumerate}

\end{theorem}

\begin{proof}
	We know that $(I,X)=I+XR[X]$. Hence $(I,X)\cap R=I$,
	and $XR[X]\cap R=\{0\}$.
	\begin{enumerate}
		\item Suppose that $(I,X)$ is an ssdf-absorbng ideal of $R[X]$.
		Let $a^2-a\in I$ for some  $a\in R$. Then $a^2-a\in(I,X)$. Since $(I,X)$ is an ssdf-absorbng ideal of $R[X]$, $a\in(I,X)$ or $a-1\in(I,X)$. Hence $a \in I$ or $a-1 \in I$. Thus $I$ is an ssdf-absorbing ideal of $R$. Conversely, assume that  $I$ is an ssdf-absorbing ideal of $R$. Let   $f(X)^2-f(X)\in(I,X)$ for some $f(X)\in R[X]$. Set $f(X)=a_0+a_1X+\cdots+a_nX^n.$ Then
		$f(X)^2-f(X)=(a_0^2-a_0)+Xh(X) \in (I,X)$ for some $h(X)\in R[X]$. Thus $a_0^2-a_0\in I$.
		Since $I$ is an ssdf-absorbing ideal of $R$,  we have $a_0\in I$ or $a_0-1\in I$.
		If $a_0\in I$, then $f(X)\in(I,X)$. If $a_0-1\in I$, then $f(X)-1\in(I,X)$.
		Hence $(I,X)$ is an ssdf-absorbing ideal of $R[X]$.
		\item  Let $I = \{0\}$. Then $XR[X] = XR[X] + I$ is an sdf-absorbing ideal of $R[X]$ if and only if $I$ is an ssdf-absorbing ideal of $R$ by Theorem \ref{ssdf-poly}(1). Furthermore, $I$ is an ssdf-absorbing ideal of $R$ if and only if $R$ has only the trivial idempotents by Theorem \ref{trivial}. Thus, $XR[X] = XR[X] + I$ is an sdf-absorbing ideal of $R[X]$ if and only if $I$ is an ssdf-absorbing ideal of $R$ if and only if $R$ has only the trivial idempotents.
	\end{enumerate}
\end{proof}

\begin{example}\label{e-poly}
	\begin{enumerate}
		\item Let $R = Z[X]$ and $p \in Z$ be a prime integer. Since $I = p^kZ$ is an ssdf-absorbing ideal of $Z$ for every integer $k\geq 1$ by Theorem \ref{ssdf-pid}, we conclude that $K = XZ[X] + I$ is an ssdf-absorbing ideal of $R = Z[X]$ for every integer $k\geq 1$ by Theorem \ref{ssdf-poly}(1).
		\item Let $K$ be as in Example \ref{e-poly}(1). Then $YZ[X, Y] + K$ is an ssdf-absorbing ideal of $Z[X, Y]$ by Theorem \ref{ssdf-poly}(1).
		\item Let $P$ be a prime ideal of $Z$, and $I$ be a proper ideal of  $Z_P$. Since $Z_P$ is a quasi-local ring, $I$ is an ssdf-absorbing ideal of $Z_P$ by Theorem \ref{local}. Hence $XZ_P[X] + I$  is an ssdf-absorbing ideal of $Z_P[X]$ by Theorem \ref{ssdf-poly}(1).
		
	\end{enumerate}
	\end{example}

\section{ ssdf-absorbing ideals in localization, ring homomorphism and product of rings}

\begin{theorem}\label{localization}
	Let $I$ be an ssdf-absorbing ideal of a ring $R$ and $S$ be a multiplicatively closed subset of $R$ such that $S \subseteq 1 + I$. Then $I_S$ is an ssdf-absorbing ideal of $R_S$.
\end{theorem}	
\begin{proof}
	Suppose that $\left(\frac{a}{s}\right)^2 - \frac{a}{s} \in I_S$ for some $\tfrac{a}{s} \in R_S$ with $a \in R$ and $s \in S$. Then $\left(\frac{a}{s}\right)^2 - \frac{a}{s}
	= \frac{a^2}{s^2} - \frac{a}{s}
	= \frac{a^2 - as}{s^2} \in I_S$.
	Hence there exists a $t \in S$ such that
	$t(a^2 - as) \in I$.
	Since $s \in S \subseteq 1+I$, we can write $s=1+u$ for some $u\in I$. Hence, $
	a^2 - as = a^2 - a(1+u) = (a^2 - a) - au$. Thus
	$t(a^2 - as) = t(a^2 - a) - t(au) \in I$.
	Since $u \in I$, we have  $t(a^2 - a) \in I$.	Since $t \in S$,  we have $t=1+v$ for some $v\in I$. Thus
	$t(a^2 - a) = (1+v)(a^2 - a) = (a^2 - a) + v(a^2 - a) \in I$.
	Since $v\in I$, it follows that $(a^2 - a)\in I$.
	Since $I$ is an ssdf-absorbing ideal and $a^2 - a \in I$, we have $a \in I$ or $a-1 \in I$.
	If $a \in I$, then $\tfrac{a}{s}\in I_S$. If $a-1 \in I$, then $\tfrac{a}{s}-1 = \tfrac{a-s}{s}$. Since $s = 1 + u$ for some $u \in I$, we have $\tfrac{a}{s} - 1 = \tfrac{a - s}{s} = \tfrac{a - 1 - u}{s}$. Since $a-1, u \in I$, we conclude that $\tfrac{a}{s} - 1 = \tfrac{a - s}{s} = \tfrac{a - 1 - u}{s}\in I_S$.
	Hence, $I_S$ is an ssdf-absorbing ideal of $R_S$.
\end{proof}
\begin{example}\label{e-localization}
	\begin{enumerate}
		\item Let $R = Z_{5Z}$. Then $15R$ is an ssdf-absorbing ideal of $R$ by Theorem \ref{local}, but $15Z$ is not an ssdf-absorbing ideal of $Z$ by Theorem \ref{ssdf-pid}.
		\item Let $R, I, K$ as in Example \ref{e-poly}(1), and $S = 1 + K$. Then $K_S$ is an ssdf-absorbing ideal of $R_S$ by Theorem \ref{localization}.
	\end{enumerate}
\end{example}
\begin{theorem} \label{ssdf-homo}
	Let $\varphi: R \to S$ be a ring homomorphism such that $\varphi(1) = 1$, and let $I\subseteq R$ and $J\subseteq S$ be ideals.
	\begin{enumerate}
		\item  If $J$ is an ssdf-absorbing ideal of $S$, then $\varphi^{-1}(J)$ is an ssdf-absorbing ideal of $R$.
		\item
		If $\varphi$ is surjective with  $\ker\varphi \subseteq I$ and
		$I$ be an ssdf-absorbing ideal of $R$, then $\varphi(I)$ is an ssdf-absorbing ideal of $S$.
		
		\item  If $\varphi$ is surjective with kernel $K=\ker\varphi$, then $\varphi(I)$ is ssdf-absorbing ideal of $S$ if and only if $(I+K)/K$ is an ssdf-absorbing ideal of  $R/K$.
	\end{enumerate}
\end{theorem}

\begin{proof}
	\begin{enumerate}
		\item
		Suppose that $J\subseteq S$ is  an ssdf-absorbing ideal. Let $a^2-a\in\varphi^{-1}(J)$ for some  $a\in R$. Then
		$\varphi(a)^2-\varphi(a) \in J$.
		Since $J$ is an ssdf-absorbing ideal we have $\varphi(a)\in J$ or $\varphi(a)-1 = \varphi(a) - \varphi(1) = \varphi(a-1)\in J$. Hence $a\in\varphi^{-1}(J)$ or $a-1\in\varphi^{-1}(J)$, so $\varphi^{-1}(J)$ is an ssdf-absorbing ideal of $R$.
		\item
		Let $a'^2-a'\in\varphi(I)$ for some $a'\in S$. Take $a\in R$ with $\varphi(a)=a'$. Then
		$\varphi(a^2-a) \in\varphi(I),$
		so there exists $i\in I$ with $\varphi(a^2-a)=\varphi(i)$, and $\varphi(a^2-a-i)=0$. Hence $a^2-a-i\in\ker\varphi$. Since $\ker\varphi\subseteq I$ we get, $a^2-a\in I$. Since $I$ is an ssdf-absorbing ideal, we have $a\in I$ or $a-1\in I$. Hence $\varphi(a) = a'\in\varphi(I)$ or $\varphi(a - 1) = a'-1\in\varphi(I)$. Thus $\varphi(I)$ is an ssdf-absorbing ideal of $S$.
		\item
		If $\varphi$ is surjective with kernel $K$, then  $S\cong R/K$. Hence, $\varphi(I)$ corresponds to $(I+K)/K$, Therefore $\varphi(I)$ is an ssdf-absorbing if and only if $(I+K)/K$ is an ssdf-absorbing ideal of $R/K$.
	\end{enumerate}
\end{proof}
In light of Theorem \ref{ssdf-homo}, we have the following corollary.
\begin{corollary}
	Let $J\subseteq I$ be ideals of a ring $R$. Then $I$ is an ssdf-absorbing ideal of $R$ if and only if  ideal $I/J$ is an ssdf-absorbing ideal of $R/J$.
\end{corollary}

\par In the following result, we investigate ssdf-absorbing ideals in product of rings.

\begin{theorem} \label{product}
	Let $R_1, R_2$ be rings, $R = R_1 \times R_2$, and let $F$ be a proper ideal of $R$. The following statements are equivalent.
	
	\begin{enumerate}
		\item $F$ is an ssdf-absorbing ideal of $R$.
		\item $F = I_1 \times R_2$ for some ssdf-absorbing proper ideal $I_1$ of $R_1$ or  $F =
		 R_1 \times I_2$ for some ssdf-absorbing proper ideal $I_2$ of $R_2$.
	\end{enumerate}
\end{theorem}

\begin{proof}
	$(1) \rightarrow (2)$. Since $F$ is a proper ideal of $R$, we know that $F = I_1 \times I_2$ for some ideals $I_1$ of $R_1$ and $I_2$ of $R_2$, where $I_1$ is a proper ideal of $R_1$ or $I_2$ is a proper ideal of $R_2$. Suppose $I_1 \not = R_1$ and $I_2 \not = R_2$. Then $\tfrac{R}{F} = \tfrac{R_1\times R_2}{I_1\times I_2} \cong \tfrac{R_1}{I_1} \times \tfrac{R_2}{I_2}$ has nontrivial idempotents, thus $F$ is not an ssdf-absorbing ideal of $R$ by Theorem \ref{trivial}, a contradiction. Thus $I_1 = R_1$ or $I_2 = R_2$. Assume that $I_2 = R_2$. Hence $F = I_1 \times R_2$. Since $F$ is an ssdf-absorbing ideal of $R$, we have $\tfrac{R}{F} = \tfrac{R_1\times R_2}{I_1\times R_2} \cong \tfrac{R_1}{I_1}$ has only the trivial idempotents by Theorem \ref{trivial}. Thus $I_1$ is an ssdf-absorbing ideal of $R_1$ by Theorem \ref{trivial}. Assume that $I_1 = R_1$. Then $F = R_1 \times I_2$. Since $F$ is an ssdf-absorbing ideal of $R$, we have $\tfrac{R}{F} = \tfrac{R_1\times R_2}{R_1\times I_2} \cong \tfrac{R_2}{I_2}$ has only the trivial idempotents by Theorem \ref{trivial}. Hence $I_2$ is an ssdf-absorbing ideal of $R_2$ by Theorem \ref{trivial}.
	
	$(2) \rightarrow (1)$.  Suppose that $F = I_1 \times R_2$ for some ssdf-absorbing proper ideal $I_1$ of $R_1$. Since $I_1$ is an ssdf-absorbing ideal of $R_1$, we have $\tfrac{R}{F} = \tfrac{R_1\times R_2}{I_1\times R_2} \cong \tfrac{R_1}{I_1}$ has only the trivial idempotents by Theorem \ref{idempotent}. Thus $F$ is an ssdf-absorbing ideal of $R$ by Theorem \ref{idempotent}. Suppose that $F =  R_1 \times I_2$ for some ssdf-absorbing proper ideal $I_2$ of $R_2$.  Since $I_2$ is an ssdf-absorbing ideal of $R_2$, we have $\tfrac{R}{F} = \tfrac{R_1\times R_2}{R_1\times I_2} \cong \tfrac{R_2}{I_2}$ has only the trivial idempotents by Theorem \ref{idempotent}. Thus $F$ is an ssdf-absorbing ideal of $R$ by Theorem \ref{idempotent}.
\end{proof}
\begin{corollary}\label{cproduct}
	Let $R_1, ..., R_n$ be rings for some integer $n \geq 2$, $R = R_1\times \cdots \times R_n$, and let $F = I_1 \times \cdots I_n$ be a proper ideal of $R$ for some ideals $I_1, ..., I_n$ of $R_1, ..., R_n$, respectively. Then $F$ is an ssdf-absorbing ideal of $R$ if and only if  $I_k $ is an ssdf-absorbing proper ideal of $R_k$ for some $1\leq k \leq n$ and for every $i \not = k$, $1 \leq i \leq n$, we have $I_i = R_i$.
	\end{corollary}
	\begin{example}\label{eproduct}
	\begin{enumerate}
		\item Let $R = Z[i] \times Z$, and $F = 49Z[i] \times 4Z$. Then $F$ is a proper ideal of $R$,  $49Z[i] = 7 ^2Z[i]$ is an ssdf-absorbing ideal of $Z[i]$ by Theorem \ref{ssdf-pid}, and $4Z$ is an ssdf-absorbing ideal of $Z$ by Theorem \ref{ssdf-pid}. However, $F$ is not an ssd-absorbing ideal of $R$ by Theorem \ref{product}.
		\item Let $R = Z_{3Z} X Z[X]$. Since every proper ideal of $Z_{3Z}$ is an ssdf-absorbing ideal of $Z_{3Z}$ by Theorem \ref{local}, we have $I\times Z[X]$ is an ssdf-absorbing ideal of $R$ for every proper ideal $I$ of $Z_{3Z}$.
	\end{enumerate}
	\end{example}

\section{  ssdf-Ideals in Idealization and Amalgamation}

\par Let $R$ be a ring and $M$ be an $R$-module. The trivial extension (also called the idealization) of $R$ is defined by
$R(+)M =\{(r, m)\mid r\in R,\, m\in M\}$, with operations $(r,e)+(s,f)=(r+s,\,e+f)$, $(r,e).(s,f)=(rs,\,rf+se)$. Then $R(+)M$
is a commutative ring with identity $(1,0)$ (for example, see \cite{huckaba} and \cite{Lambek}).
Note that if $F$ is an ideal of $R(+)M$, then $F =  I(+)N=\{(i,n)\mid i\in I,\,n\in N\}$,
for some ideal $I$ of $R$ and a submodule $N$ of $M$ such that $IM \subseteq N$.

In the following result, we characterize ssdf-absorbing ideals in idealization rings, but first, we state the following lemma.
\begin{lemma}\label{l-r(+)m}
	Let $R$ be a ring, $I$ be an ssdf-absorbing proper ideal of $R$,  $M$ be an $R$-module and $N$ be a submodule of $M$ such that $IM \subseteq N$. If $x^2 - x \in I(+) N$  for some $ x = (r, m) \in R(+)M$, then $m \in N$. Note that $I (+) N$ is a proper ideal of $R(+)M$.
\end{lemma}
\begin{proof}
	Let $x = (r, m) \in R(+) M$ such that $x^2 - x = (r^2 - r, (2r - 1)m) \in I(+) N$. Thus $(2r - 1)m \in N$. Since $I$ is an ssdf-absorbing ideal of $R$ and $r^2 - r = r(r-1) \in I$, we conclude that $r \in I$ or $r-1 \in I$. Suppose that $r \in I$. Since $r \in I$ and $IM \subseteq N$, we have $2rm \in N$. Since $2rm \in N$ and  $(2r - 1)m = 2rm - m \in N$, we conclude that $m \in N$. Suppose that $r - 1 \in I$. Since $r - 1 \in I$ and $IM \subseteq N$, we have $2(r-1)m \in N$. Since $(2r - 1)m \in N$ and  $2(r - 1)m = 2rm -2m = (2r - 1)m - m \in N$, we conclude that $m \in N$.
	\end{proof}
	
\begin{theorem} \label{t-r(+)m}
	Let $R$ be a ring, $I$ be proper ideal of $R$, $M$ be an $R$-module and $N$ be a submodule of $M$ such that $IM \subseteq N$. Then $I(+) N$ is an ssdf-absorbing ideal of $R(+)M$ if and only if $I$ is an ssdf-absorbing ideal of $R$.
\end{theorem}
\begin{proof}
	Assume that $I$ is an ssdf-absorbing ideal of $R$. Let $x = (r, m) \in R(+)M$ such that $x^2 - x  = x(x-1) = (r, m)(r-1, m) \in I(+)N$. Then $m \in N$ by Lemma \ref{l-r(+)m}. Since $I$ is an ssdf-absorbing ideal of $R$ and $m \in N$, we conclude that $x = (r, m) \in I(+)M$ or $x - 1 = (r-1, m) \in I(+)N$. Thus $I(+) N$ is an ssdf-absorbing ideal of $R(+)M$. Conversely, Assume that $I(+)N$ is an ssdf-absorbing ideal of $R(+)M$. Let $r \in R$ such that $r^2 - r = r(r-1) \in I$. Hence $(r, 0)^2 - (r, 0) = (r, 0)(r - 1, 0) \in I(+)N$. Since $I(+)N$ is an ssdf-absorbing ideal of $R(+)M$, we conclude that $(r, 0) \in I(+)N$ or $(r-1, 0) \in I(+)N$. Thus $r \in I$ or $r-1 \in R$. Hence $I$ is an ssdf-absorbing ideal of $R$.
\end{proof}
\begin{remark}\label{r-r(+)m}
Let $A = R (+)M$ for some ring $R$ and some $R$-module $M$. It is known that a proper ideal $F$ of  $A$ is a prime ideal of $A$ if and only if $F = P (+)M$ for some prime ideal $P$ of $R$. Thus, $A$ is a quasi-local ring if and only if $R$ is a quasi-local ring.
\end{remark}
\begin{theorem}\label{tt-r(+)m}
	Let $A = R (+)M$ for some ring $R$ and $R$-module $M$. Then every proper ideal of $A$ is an ssdf-absorbing ideal of $A$ if and only if $R$ is quasi-local.
		\end{theorem}
		\begin{proof}
			Since $A$ is a quasi-local ring if and only if $R$ is a quasi-local ring by Remark \ref{r-r(+)m}, the proof is clear by Corollary \ref{nc1}.
		\end{proof}
\begin{example}\label{e-r(+)m}
	\begin{enumerate}
		\item Let $R = Z$, $M = 6Z$ is an $R$-module, and $A = R(+)M$. Since $I = 4Z$ is an ssdf-absorbing ideal of $R$ by Theorem \ref{ssdf-pid} and $N = 24Z$ is a submodule of $M$ such that $IM \subseteq N$, we conclude that $K = I(+) N$ is an ssdf-absorbing ideal of $A$ by Theorem \ref{t-r(+)m}.
		\item Let $A = Z[X] (+)Z[X]$. Since $25Z$ is an ssdf-absorbing ideal of $Z$ by Theorem \ref{ssdf-pid}, we conclude that $I = XZ[X] + 25Z$ is an ssdf-absorbing ideal of $Z[X]$ by Theorem \ref{ssdf-poly}. Hence $I (+) Z[X]$ is an ssdf-absorbing ideal of $A$ by Theorem \ref{t-r(+)m}.
			\item Let $R = Z[i]$, $M = (i + 1)Z[i]$ is an $R$-module, and $A = R(+)M$. Since $I = 5Z[i]$ is not a primary ideal of $R$, $I$ is not an ssdf-absorbing ideal of $R$ by Theorem \ref{ssdf-pid}. Hence, the ideal $K = I (+) (5i + 5)Z[I]$ of $A$  is not an ssdf-absorbing ideal of $A$ by Theorem \ref{t-r(+)m}. Since $I = 2Z[i]$ is  a primary ideal of $R$, $I$ is an ssdf-absorbing ideal of $R$ by Theorem \ref{ssdf-pid}. Hence, the ideal $K = I (+) I$ of $A$  is an ssdf-absorbing ideal of $A$ by Theorem \ref{t-r(+)m}.
		\item Let $R = Z_{3Z}$ (note that $R$ is the localized ring at the prime ideal $3Z$ of $Z$), and let $M = Q$ be the field of all rational numbers. Since $R$ is a quasi-local ring, every proper ideal of $ A = R (+) M$ is an ssdf-absorbing ideal of $A$ by Theorem \ref{tt-r(+)m}.
	\item Let $R = Z_{25}$, and  $M = 5R$ is an $R$-module.   Since $R$ is a quasi-local ring, every proper ideal of $ A = R (+) M$ is an ssdf-absorbing ideal of $A$ by Theorem \ref{tt-r(+)m}.
	\end{enumerate}
\end{example}

\par Let $R$ be a ring and $I$ be a proper  ideal of $R$. The amalgamated duplication of R along
the ideal I is defined by $R\bowtie I= \{(a,a+i) \mid a\in R, i \in I\}$ is a subring of $R \times R$. Also if $f:R\to S$  is a ring homomorphism and $J $ is an ideal of $S$, then the amalgamation of $R$  and $S$ along $J$ with respect to $f$ is defined by $R\bowtie_J S=\{(a,f(a)+j) \mid a\in R, j \in J\}$ is a subring of $R\times S$.
\begin{theorem} \label{AMAL}
	Let $R, S$ be commutative rings, $f:R\to S$ be a ring homomorphism such that $f(1) = 1$, $J$ be an ideal of $S$,
	and let $I$ be a proper ideal of $R$. Then
	$I\bowtie_J S$  is an ssdf-absorbing ideal of $ R\bowtie_J S$ if and only if $I$ is an ssdf-absorbing of $R$.
\end{theorem}

\begin{proof}
	Suppose that  $I\bowtie_J S$  is an ssdf-absorbing ideal of $ R\bowtie_J S$. Let $a(a-1)\in I$ for some $a\in R$. Take
	$\alpha =(a,f(a))\in  R\bowtie_J S$. Then
$\alpha(\alpha-(1, 1))=(a, f(a))(a-1, f(a-1))\in I \bowtie_J S$.
Since $I\bowtie_J S$  is an ssdf-absorbing ideal of $ R\bowtie_J S$, $\alpha\in  I\bowtie_J S$ or $\alpha-(1,1)\in I\bowtie_J S$.
	Hence $a\in I$ or $a-1\in I$. Thus $I$ is an ssdf-absorbing ideal of $R$. Conversely, Assume that $I$ is an ssdf-absorbing ideal. Let $\beta(\beta-(1,1))\in I\bowtie_J S $ for some $\beta=(a,f(a)+j)\in R\bowtie_J S$. Thus
	$(a, f(a) + j)(a-1, f(a-1)+j) \in I\bowtie_J S$. Hence  $a(a-1)\in I$.
	Since $I$ is an ssdf-absorbing ideal of $R$, we have  $a\in I$ or $a-1\in I$. Thus $\beta\in I\bowtie_J S$ or $\beta-(1,1)\in I\bowtie_J S$. Thus $I\bowtie_J S$  is an ssdf-absorbing ideal of  $R\bowtie_J S$ .
\end{proof}
\begin{example}
	\begin{enumerate}
		\item Let $K = XZ[X] + p^kZ$ be the ideal in Example \ref{e-poly}(1).  Since $K$ is an ssdf-absorbing ideal of $Z[X]$, we have $K\bowtie_{15Z[x]} Z[X]$ is an ssdf-absorbing ideal of $Z[X] \bowtie_{15Z[X]} Z[X]$ by Theorem \ref{AMAL}.
		\item Let $A = Z[X, Y]$, $P = (X, Y)A$ is a prime ideal of $A$, and $R = A_P$. Since every proper ideal of $R$ is an ssdf-absorbing ideal of $R$ by Theorem \ref{local}, we conclude that $(x^2  - y^2)R \bowtie_{(x^3 + y, y^2 + x )R} R$ is an ssdf-absorbing ideal of $R \bowtie_{(x^3 +y, y^3 + x)R} R$ by Theorem \ref{AMAL}.
	\end{enumerate}
\end{example}
Recall from \cite{sdf-ideal} that a proper ideal  $I$ of  a ring $R$ is called an {\it sdf-absorbing} ideal of $R$ if whenever $a^2 - b^2 \in I$ for some $0\neq a, b \in R$, then  $a+b \in I$ or $a - b \in I$.
The following examples illustrate that ssdf-absorbing ideals and sdf-absorbing ideals are logically independent concepts.

\begin{example} \label{ssdf-sdf}
	\begin{enumerate}
		\item Let $R = Z \times Z$. Then $ I = 2Z\times 3Z$ is an sdf-absorbing ideal of $R$ by \cite[Theorem 4.12]{sdf-ideal}, but $I$ is not an ssdf-absorbing ideal of $R$ by Theorem \ref{product}.
		
		\item
		Let $	R = Z_3 \times Z_4$
		and  $I = \{0\} \times \{0,2\} =\{(0,0),(0,2)\}.$ Then  $I$  is an sdf-absorbing ideal of $R$ by \cite[Theorem 4.13(c)]{sdf-ideal}, but $I$ is not an ssdf-absorbing ideal of $R$ by Theorem \ref{product}.
		\item
		Let $R=Z_8$. Then the ideal
		$I = 4Z =  \{0,4\}$ is an  ssdf-absorbing ideal of $R$ by Theorem \ref{local},  but I is not an sdf-absorbing idealof R; for
		let $a=2$ and $b=4$. Then
		$a^2 - b^2 = 4 - 0 = 4 \in I$, but
		$a-b = 6 \notin I$ and  $ a+b = 6 \notin I$.
		Hence $I$ is not an sdf-absorbing ideal of $R$.
		\item Let $R, M, A, I$  $N$ and $K$ as in Example \ref{e-r(+)m}(1). Then $K$ is an ssdf-absorbing ideal of $A$, but $K$ is not an sdf-absorbing ideal of $A$ by \cite[Theorem 4.16]{sdf-ideal}.
	\end{enumerate}
\end{example}
\vskip0.1in
{\bf On behalf of all authors, the corresponding author states that there is no conflict of interest}.
\newline\newline
{\bf  On behalf of all authors, the corresponding author confirms and declares: No funds, grants, or other support were received from any organizations or individuals}

\bibliographystyle{plain}

\bibliography{sn-bibliography.bib}

@book{Nath,
	author = "Jacobson, Nathan",
	title = "Basic Algebra II, 2nd
ed.,",
	year = "1989",
	publisher = "W. H. Freeman and
Company, New York"
}

@article{BADAWI,
	author = "Badawi, A.",
	title = "On 2-absorbing ideals of commutative rings",
	year = "2007",
	journal = "Bulletin of the Australian Mathematical Society",
	volume = "75",
	number = "3",
	pages = "417-429"
}

@article{ANDERSON,
		author = "Anderson, DD and Bataineh, Malik",
	title = "Generalizations of prime ideals",
	year= "2008",
	journal = "Communications in Algebra",
	volume = "36",
	number = "2",
	pages = "686-696"
}

@book{SHARP,
	author = "Sharp, RY",
	title = "Steps in commutative algebra",
	year = "2000",
	publisher = "Cambridge University Press",
	number = "51"
}

@inproceedings{kaplansky,
		author = "Kaplansky, I.",
	title = "Commutative rings",
	year = "2006",
	booktitle = "Conference on Commutative Algebra: Lawrence, Kansas 1972",
	organization = "Springer",
	pages = "153-166"
}

@article{sdf-ideal,
 	author = "Anderson, DF and Badawi, A. and Coykendall, J.",
 	title = "Square-difference factor absorbing ideals of a commutative ring",
 	year = "2650198, 2025",
 	journal = "Journal of Algebra and Its Applications",
		number = "https://www.worldscientific.com/doi/10.1142/S0219498826501987"
 	
 }

@book{FILD,
	author = "Kaplansky, I.",
	title = "Fields and rings",
	year = "1972",
	publisher = "University of Chicago Press"
}

@book{Lambek,
	author    = "Lambek, J.",
	title     = "Lectures on Rings and Modules",
	year      = "1966",
	publisher = "Blaisdell"	
}

@book{Goodearl,
	author    = {Goodearl, K.R.},
	title     = {Von Neumann Regular Rings},
	series    = {Monographs and Studies in Mathematics},
	publisher = {Pitman},
	year      = {1979},
	edition   = {2nd},
	note      = {Revised edition: Krieger, 1991}
}

@book{huckaba,
	author = "Huckaba, J. A.",
	title = "Commutative rings with zero divisors",
    publisher = {CRC Press},
	year = "1988"
}

@article{na,
		author = "Badawi, A.",
	title = "On abelian $\pi$-regular rings",
	year= "1997",
	journal = "Communications in Algebra",
	volume = "25",
	number = "4",
	pages = "1009--1021"
}

@article{naa,
		author = "Anderson, DF. and Badawi, A.",
	title = "Von Neumann regular and related elements in commutative rings",
	year= "2012",
	journal = "Algebra colloquium",
	volume = "19",
	number = "(spec01)",
	pages = "1017--1040"
}

@article{sdfp-ideal,
 	author = "Khasan, Hani and Celikel, Ece and Tekir, Unsal",
 	title = "Square-difference factor absorbing primary ideals of commutative rings",
 	year = "2750082, 2025",
 	journal = "Journal of Algebra and Its Applications"
 	 	
 }

@article{sh,
		author = "Hizem, Sana",
	title = "On Square-Difference Factor Absorbing Ideals",
	year= "2026",
	journal = "Ricerche di Matematica",
	volume = "75",
	number = "4",
	pages = "2369–2376"
}

\end{document}